\pdfoutput=1
\documentclass[reqno, 12pt]{amsart}

\def\ssign{\textsection\nobreak\hspace{1pt plus 0.3pt}}
\makeatletter
\@ifundefined{@secnumfont}{}{%
	\newif\if@sectsign \@sectsigntrue
	\def\@seccntformat#1{%
		\protect\textup{\protect\@secnumfont
			\ifnum\pdfstrcmp{#1}{section}=\z@
				\if@sectsign \protect\ssign\csname the#1\endcsname\protect\enspace
				\else \csname the#1\endcsname\protect\@secnumpunct\fi
			\else
				\csname the#1\endcsname\protect\@secnumpunct
			\fi
		}%
	}%
	\@ifundefined{appendix}{}{\g@addto@macro\appendix{\@sectsignfalse}}%
}
\makeatother

\usepackage[T2A, T1]{fontenc}
\usepackage{lmodern}
\usepackage[russian, british]{babel}
\usepackage[babel]{microtype}

\usepackage{amsmath,amssymb,amsthm}
\usepackage{mathrsfs}
\usepackage{mathabx}\changenotsign
\usepackage{dsfont}
\usepackage{scalerel}
\usepackage{graphicx}
\usepackage{trimclip}

\usepackage{geometry}
\usepackage{xcolor}
\usepackage[backref]{hyperref}
\hypersetup{
	colorlinks,
	linkcolor={red!60!black},
	citecolor={green!60!black},
	urlcolor={blue!60!black}
}

\usepackage[open,openlevel=2,atend]{bookmark}

\usepackage[abbrev,msc-links,backrefs]{amsrefs}
\usepackage{doi}

\renewcommand{\PrintDOI}[1]{\doi{#1}}

\usepackage{url}
\numberwithin{equation}{section}
\numberwithin{figure}{section}

\usepackage{calc}
\usepackage{enumitem}

\theoremstyle{plain}
\newtheorem{thm}{Theorem}[section]
\newtheorem{fact}[thm]{Fact}
\newtheorem{prop}[thm]{Proposition}

\newtheorem{lemma}[thm]{Lemma}

\theoremstyle{definition}

\theoremstyle{remark}

\let\eps=\varepsilon
\let\theta=\vartheta
\let\rho=\varrho
\let\phi=\varphi

\let\polishlcross=\l
\DeclareRobustCommand{\l}{\ifmmode\ell\else\polishlcross\fi}
\ifdefined{\def\l{l}}\fi

\usepackage{textcase}

\def\FF{\mathds F}
\def\NN{\mathds N}

\def\RR{\mathds R}

\def\CC{\mathds C}
\def\Ind{\mathds 1}
\makeatletter
\def\@defcal#1{\expandafter\def\csname c#1\endcsname{{\mathcal{#1}}}}
\def\@defscr#1{\expandafter\def\csname cc#1\endcsname{{\mathscr{#1}}}}
\def\@deffrak#1{\expandafter\def\csname f#1\endcsname{{\mathfrak{#1}}}}
\@tfor\next:=ABCDEFGHIJKLMNOPQRSTUVWXYZ\do{\expandafter\@defcal\next}
\@tfor\next:=ABCDEFGHIJKLMNOPQRSTUVWXYZ\do{\expandafter\@defscr\next}
\@tfor\next:=ABCDEFGHIJKLMNOPQRSTUVWXYZ\do{\expandafter\@deffrak\next}
\@tfor\next:=abcdefghjklmnopqrstuvwxyz\do{\expandafter\@deffrak\next}
\makeatother

\makeatletter
\def\moverlay{\mathpalette\mov@rlay}
\def\mov@rlay#1#2{\leavevmode\vtop{   \baselineskip\z@skip
		\lineskiplimit-\maxdimen
\ialign{\hfil$\m@th#1##$\hfil\cr#2\crcr}}}
\newcommand{\charfusion}[3][\mathord]{
	#1{\ifx#1\mathop\vphantom{#2}\fi
		\mathpalette\mov@rlay{#2\cr#3}
	}
\ifx#1\mathop\expandafter\displaylimits\fi}
\makeatother

\newcommand{\bigdcup}{\charfusion[\mathop]{\bigcup}{\cdot}}

\DeclareFontFamily{U}  {MnSymbolC}{}
\DeclareSymbolFont{MnSyC}         {U}  {MnSymbolC}{m}{n}
\DeclareFontShape{U}{MnSymbolC}{m}{n}{
	<-6>  MnSymbolC5
	<6-7>  MnSymbolC6
	<7-8>  MnSymbolC7
	<8-9>  MnSymbolC8
	<9-10> MnSymbolC9
	<10-12> MnSymbolC10
<12->   MnSymbolC12}{}
\DeclareMathSymbol{\powerset}{\mathord}{MnSyC}{180}

\let\lra=\longrightarrow
\let\to=\lra

\makeatletter
\def\@shortto@sub_#1{_{\begingroup\let\to\rightarrow#1\endgroup}}
\newcommand{\@withshortto}[1]{#1\@ifnextchar_\@shortto@sub\relax}
\@for\@op:=lim,limsup,liminf,varlimsup,varliminf,varinjlim,varprojlim,projlim,injlim\do{%
	\@ifundefined{\@op}{}{%
		\expandafter\let\csname @save@\@op\expandafter\endcsname\csname\@op\endcsname
		\protected\expandafter\edef\csname\@op\endcsname{\noexpand\@withshortto\expandafter\noexpand\csname @save@\@op\endcsname}%
	}%
}
\makeatother

\makeatletter
\newcommand{\stmry@slash}[2]{
	\hbox{\check@mathfonts
		\ifx#1\scriptstyle\fontsize{\sf@size}{\z@}\selectfont
		\else\ifx#1\scriptscriptstyle\fontsize{\ssf@size}{\z@}\selectfont
		\fi\fi
		\usefont{U}{stmry}{m}{n}\char#2}}
\newcommand{\arrownot}{\mathrel{\mathpalette\stmry@slash{"58}}}
\newcommand{\Arrownot}{\mathrel{\mathpalette\stmry@slash{"59}}}
\makeatother

\newlength\tarrowwd \newlength\tarrowmin \newlength\tarrowdp
\DeclareRobustCommand{\tarrow}[2][-1.6pt]{\settowidth\tarrowwd{$\scriptstyle#2$}%
	\addtolength\tarrowwd{10pt}\settowidth\tarrowmin{$\longrightarrow$}%
	\settodepth{\tarrowdp}{$\scriptstyle#2$}%
	\mathrel{\mathop{\ifdim\tarrowwd>\tarrowmin
		\hbox to \tarrowwd{\rightarrowfill}\else \longrightarrow \fi}%
		\limits^{\vphantom{f}\raisebox{\dimexpr#1+\tarrowdp\relax}[0pt][0pt]{$\scriptstyle#2$}}}}
\DeclareMathSymbol{\cstar}{\mathbin}{symbols}{"03}

\makeatletter
\@ifpackageloaded{mathabx}{}{%
	\DeclareFontFamily{U}{matha}{\hyphenchar\font45}%
	\DeclareFontShape{U}{matha}{m}{n}{<-11> matha10 <11-> matha12}{}%
	\DeclareSymbolFont{matha}{U}{matha}{m}{n}%
}%
\DeclareMathSymbol{\hp@RU}{\mathord}{matha}{"E1}
\DeclareMathSymbol{\hp@LU}{\mathord}{matha}{"E0}
\newcommand{\hpsc}{0.6}\newcommand{\hpgapn}{3}\newcommand{\hpbot}{0.68}
\newcommand{\hpbarb}{0.55}\newcommand{\hpoh}{0.1}\newcommand{\hpminf}{0.5}\newcommand{\hpov}{0.04}\newcommand{\hpdx}{0}
\newcommand{\rhpinL}{0.1}\newcommand{\rhpinR}{0.0}
\newcommand{\lhpinL}{0.1}\newcommand{\lhpinR}{0.0}
\newsavebox\hpA\newsavebox\hpG\newsavebox\hpB\newsavebox\hpF\newsavebox\hpL\newsavebox\hpSl
\newdimen\hp@li\newdimen\hp@L\newdimen\hp@gap\newdimen\hp@dx\newdimen\hp@bs\newdimen\hp@oh\newdimen\hp@rw\newdimen\hp@ov\newdimen\hp@ri\newdimen\hp@xi\newif\ifhp@cramp
\def\hp@nil{}
\def\@hpfirst#1#2\hp@nil{\ifcat A\noexpand#1\sbox\hpF{$\m@th\SavedStyle#1$}\else\sbox\hpF{$\m@th\SavedStyle#1#2$}\fi}
\def\@hplast#1{\ifx#1\hp@nil\else\def\@hplastv{#1}\expandafter\@hplast\fi}
\newcommand{\hp@setA}[1]{%
	\sbox\hpA{$\m@th\SavedStyle\kern-\nulldelimiterspace\radical\z@{#1}$}%
	\dimen@=1.25\fontdimen8\textfont3
	\if D\m@switch \dimen@=\fontdimen8\textfont3 \advance\dimen@.25\fontdimen5\textfont2 \fi
	\if S\m@switch \dimen@=1.25\fontdimen8\scriptfont3 \fi
	\if s\m@switch \dimen@=1.25\fontdimen8\scriptscriptfont3 \fi
	\advance\dimen@-\ht\hpA \ht\hpA=-\dimen@}
\newcommand{\hp@common}[3]{%
	\ifhp@cramp \hp@setA{#3}\else \sbox\hpA{$\m@th\SavedStyle#3$}\fi
	\@hpfirst#3\hp@nil \@hplast#3\hp@nil \sbox\hpL{$\m@th\SavedStyle\@hplastv$}%
	\hp@li=#1\wd\hpF \hp@ri=#2\wd\hpL
	\hp@L=\wd\hpA \advance\hp@L-\hp@li \advance\hp@L-\hp@ri
	\hp@bs=\hpbarb\wd\hpG \hp@oh=\hpoh\ht\hpG
	\hp@xi=\fontdimen8\textfont3
	\if S\m@switch\hp@xi=\fontdimen8\scriptfont3\fi \if s\m@switch\hp@xi=\fontdimen8\scriptscriptfont3\fi
	\hp@dx=\hpdx\wd\hpA \hp@ov=\hpov\wd\hpG}
\newcommand{\hp@overgap}{\hp@gap=\hpgapn\hp@xi \@tempdima=\hpbot\ht\hpG \advance\hp@gap-\@tempdima}
\newcommand{\hp@overbox}[2]{\mathord{\vbox{\offinterlineskip\ialign{##\cr
	\hbox to\wd\hpA{\kern#1#2\hfil}\cr
	\noalign{\kern\hp@gap}\hbox{\usebox\hpA}\cr}}}}
\newcommand{\hpdrawR}{%
	\ifdim\hp@L<\wd\hpG
		\clipbox{\dimexpr\wd\hpG-\hp@L\relax{} 0pt 0pt \dimexpr-\hp@oh\relax{}}{\usebox\hpG}%
	\else
		\hbox to\dimexpr\hp@rw+\hp@ov\relax{\cleaders\hbox{\usebox\hpSl}\hfil}\kern-\hp@ov\usebox\hpB%
	\fi}
\newcommand{\hp@bR}[3]{\hp@cramptrue
	\sbox\hpG{\scalebox{\hpsc}{$\m@th\SavedStyle\hp@RU$}}%
	\hp@common{#1}{#2}{#3}%
	\ifdim\hp@L<\hpminf\wd\hpG \hp@L=\hpminf\wd\hpG \fi
	\hp@rw=\hp@L \advance\hp@rw-\wd\hpG \advance\hp@rw\hp@bs
	\sbox\hpB{\clipbox{\dimexpr\hp@bs\relax{} 0pt 0pt \dimexpr-\hp@oh\relax{}}{\usebox\hpG}}%
	\sbox\hpSl{\clipbox{\dimexpr\wd\hpG*1/5\relax{} 0pt \dimexpr\wd\hpG*39/50\relax{} 0pt}{\usebox\hpG}}%
	\hp@overgap \hp@overbox{\dimexpr\wd\hpA-\hp@ri-\hp@L+\hp@dx\relax}{\hpdrawR}}
\newcommand{\hpdrawL}{%
	\ifdim\hp@L<\wd\hpG
		\clipbox{0pt 0pt \dimexpr\wd\hpG-\hp@L\relax{} \dimexpr-\hp@oh\relax{}}{\usebox\hpG}%
	\else
		\usebox\hpB\kern-\hp@ov\hbox to\dimexpr\hp@rw+\hp@ov\relax{\cleaders\hbox{\usebox\hpSl}\hfil}%
	\fi}
\newcommand{\hp@bL}[3]{\hp@cramptrue
	\sbox\hpG{\scalebox{\hpsc}{$\m@th\SavedStyle\hp@LU$}}%
	\hp@common{#1}{#2}{#3}%
	\ifdim\hp@L<\hpminf\wd\hpG \hp@L=\hpminf\wd\hpG \fi
	\hp@rw=\hp@L \advance\hp@rw-\wd\hpG \advance\hp@rw\hp@bs
	\sbox\hpB{\clipbox{0pt 0pt \dimexpr\hp@bs\relax{} \dimexpr-\hp@oh\relax{}}{\usebox\hpG}}%
	\sbox\hpSl{\clipbox{\dimexpr\wd\hpG*39/50\relax{} 0pt \dimexpr\wd\hpG*1/5\relax{} 0pt}{\usebox\hpG}}%
	\hp@overgap \hp@overbox{\dimexpr\hp@li+\hp@dx\relax}{\hpdrawL}}
\NewDocumentCommand\rharp{O{\rhpinL}O{\rhpinR}m}{\ThisStyle{\hp@bR{#1}{#2}{#3}}}
\NewDocumentCommand\lharp{O{\lhpinL}O{\lhpinR}m}{\ThisStyle{\hp@bL{#1}{#2}{#3}}}
\makeatother
\let\seq=\rharp

\let\wh=\widehat
\newcommand{\Spec}{\mathrm{Spec}}
\newcommand{\Hen}{\mathrm{H}}
\newcommand{\Eng}{\mathrm{E}}

\newcommand{\codim}{\mathrm{codim}}
\newcommand{\supp}{\mathrm{supp}}
\let\lmt=\longmapsto
\let\sigma=\varsigma
\let\sm=\setminus
\begin{document}
\title[The last Schoen Theorem]{The last Schoen Theorem}
\author{Joanna Polcyn}
\author{Christian Reiher}
\author{Tomasz Schoen}

\begin{abstract}
	If a subset \(A\) of a finite binary vector space has positive 
	density \(\alpha\), then the set~\({6A-6A}\) contains a subspace of 
	codimension at most \(180\log^2(\alpha^{-1})\). 
\end{abstract}

\maketitle

\section{Introduction}\label{sec:intro}
\subsection{Personal introduction}
Obtaining strong quantitative versions of Bogolyubov's lemma was among the last 
major research topics the third author was deeply thinking about. Fifteen years 
ago he briefly held the world record in this endeavour~\cite{Sch11}, but his 
bounds were quickly superseded by Sanders~\cite{San12}, who showed that if a 
subset \(A\) of a finite abelian group has density~\(\alpha\), then \(2A-2A\) 
contains a Bohr set of rank \(O(\log^4(2\alpha^{-1}))\) and 
radius~\(\Omega(\log^{-4}(2\alpha^{-1}))\). 
Tomasz had some concrete ideas for going further---inside~\(3A-3A\)
he wanted to find a Bohr set of smaller rank \(O(\log^2(2\alpha^{-1}))\) 
and larger radius \(\Omega(\log^{-2}(2\alpha^{-1}))\)\footnote{For practical applications, the difference between having a large Bohr 
set in \(2A-2A\) or \(3A-3A\) is negligible. While controlling radius and rank 
is fairly important, it only matters 
that for some absolute constant \(n\) the large Bohr set is found in \(nA-nA\).
See also the discussion of Problem~50 in Green's list~\cite{Green100}.}. 
 
Whether this is achievable remains open, but Tomasz had a ``secret manuscript'' 
explaining his approach and partial results, which he kindly 
shared with the two other authors. There was still some missing piece that needed 
to be found, but despite a lot of effort our attempts remained unsuccessful. 

While Tomasz's faith in the eternal life was absolute, his mortal life was cut 
short at the end of 2024, when he was just~\(57\) years old. His passing left a 
profound void and we mainly thought about different topics since then. Recently, 
we got curious again whether we just overlooked something obvious in those days 
and asked our favourite AI expert Jan Ouborny to show the secret manuscript to 
an~LLM. He returned with an argument addressing binary vector spaces. In this 
setting, Bohr sets are just linear subspaces; except for the fact that the 
explicit constant had the value of \(32\,000\) rather than \(180\), the precise 
statement Jan's agents found read as follows. 

\begin{thm}\label{thm:main}
	For every nonempty subset \(A\) of a finite binary vector space \(G\) with 
	density~\(\alpha\), the set \(6A-6A\) contains a subspace of \(G\) whose 
	codimension is at most \(180\log^2(\alpha^{-1})\). 
\end{thm}

Here, the density of \(A\) is \(\alpha=\frac{|A|}{|G|}\), the subset \(6A-6A\) of \(G\) 
consists of all expressions of the form \((a_1+\dots+a_6)-(a_7+\dots+a_{12})\), 
where \(a_1, \dots, a_{12}\in A\), and the logarithm is natural.    
   
\subsection{Mathematical introduction} Consider a subset \(A\) of a finite 
abelian group \(G\) with density \(\alpha=\frac{|A|}{|G|}\). A classical theorem 
of Bogolyubov~\cite{Bo39}, as adapted to this situation by Ruzsa~\cite{Ruz94}, 
asserts that the sum-set \(2A-2A=A+A-A-A\) possesses a prima facie unexpectedly 
large structured subset. Notably, there is a set \(S\) of at most \(\alpha^{-2}\) 
characters of~\(G\) such that the {\it Bohr set} 
\[
	\bigl\{x\in G\colon |1-\gamma(x)|\le\sqrt{2} \text{ for every } \gamma\in S\bigr\}
\]
is contained in \(2A-2A\). For reasons that will become apparent in due course, 
we will mainly be concerned with the finite field model in this article (see 
the surveys by Green~\cite{Gr05}, Wolf~\cite{Wolf15}, and Peluse~\cite{Pe24}). 
When \(G\) is just a binary vector space, which is the case that interests us 
most, or where at least we have the most to say, the aforementioned result 
simplifies to \(2A-2A\) containing a subspace of \(G\) whose codimension is 
at most \(\alpha^{-2}\). 

An immediate quantitative question this result gives rise to is to determine, 
for every natural number \(n\ge 2\), the least function \(f_n(\alpha)\) such 
that for every subset \(A\) of a binary vector space with density \(\alpha\), 
the sum-set \(nA-nA\) contains a subspace whose codimension is bounded 
by \(f_n(\alpha)\). The non-existence of \(f_1\) can be seen by 
taking \(A\subseteq\FF_2^m\) to be a Hamming ball of radius \(\frac m2-\sqrt{m}\) 
(see~\cite{Green100}*{Problems~51 and 52}). As the example of~\(A\) itself 
being an affine subspace shows, we have 
\(f_n(\alpha)\ge \lfloor\log_2(\alpha^{-1})\rfloor\) for all \(n\ge 2\) 
and \(\alpha\in (0, 1]\). In applications of upper bounds on \(f_n(\alpha)\), 
the precise value of \(n\) is usually irrelevant and all that matters is having 
reached a good asymptotic understanding as \(\alpha\) tends to \(0\).     

Apart from its intrinsic appeal, the Bogolyubov problem has historically been 
relevant to quantitatively strong versions of Freiman's theorem, inverse results 
on Gowers uniformity norms, and certain questions in arithmetic Ramsey 
theory~\cites{SS14, SS16}. 
Whilst it turned out that most of these topics can also be approached
by other, often more efficient methods, the problem is still featured prominently 
in Peluse's recent survey~\cite{Pe24}.
 
In combination with Chang's spectral lemma quoted as Lemma~\ref{lem:21} below,
the Bogolyubov-Ruzsa argument establishing \(f_2(\alpha)\le \alpha^{-2}\) 
can be strengthened to \(f_2(\alpha)\le 2\alpha^{-1}\log(\alpha^{-1})\). 
The third author~\cite{Sch11} later showed 
\(f_3(\alpha)\le \exp\bigl(O\bigl(\sqrt{\log(2\alpha^{-1})}\bigr)\bigr)\),
which was quickly improved by Sanders~\cite{San12} 
to \(f_2(\alpha)\le O\bigl(\log^4(2\alpha^{-1})\bigr)\). 
Thus the bound \(f_6(\alpha)\le O\bigl(\log^2(\alpha^{-1})\bigr)\) demonstrated here 
can be thought of as achieving the presumably easier half of the way towards 
the conjectured optimal statement that \(f_n=O\bigl(\log(\alpha^{-1})\bigr)\) 
holds for some natural number~\(n\), which would be called the polynomial 
Bogolyubov theorem should it ever materialise. 

At the beginning of Section~\ref{sec:proof}, when there will be  
more background material we can refer to, we shall provide further details on the 
proof strategies pursued in~\cites{Sch11, San12}, the secret manuscript, and the 
present work. 

Here it suffices to say that the required subspace is constructed 
as the orthogonal complement of a spectrum of a certain probability measure~\(p\) 
on~\(G\), which has two properties that are difficult to reconcile. 
First, \(p\)~is fairly uniform in the sense that we 
have \(N\|p\|_\infty=\exp(O(\log^2(\alpha^{-1})))\). Second,~\(p\) is 
required to align with another probability measure \(t\) concentrated on \(3A-3A\);
more precisely, we require \(\|p\star \sqrt{t}\|_2^2\ge \frac12+\Omega(1)\).  
In order to find the appropriate measure~\(p\), we consider a sequence~\((p_m)\) 
consisting of~\(\Theta(\log(\alpha^{-1}))\) candidates, all of which are sufficiently 
uniform. We then argue that the sum of defects \(\sum_m(1- \|p_m\star \sqrt{t}\|_2^2)\) 
is majorised by a sum telescoping to \(O(\log(\alpha^{-1}))\), which forces one of them 
to be sufficiently small. 
This step will involve an entropy inequality that is, 
conceptually speaking, still somewhat mysterious to us (Proposition~\ref{lem:mystery}), 
although we managed to simplify its proof (see Section~\ref{sec:mystery}).  

Finally, we would like to point out that the argument can be adjusted to groups 
of bounded torsion. Explicitly, if \(\ell G=0\) and \(A\subseteq G\) has density 
\(\alpha\), then \((2\ell+2)A-(2\ell+2)A\) contains a subgroup whose index is 
at most \(\exp(O_\ell(\log^2(\alpha^{-1})))\) (see Theorem~\ref{thm:51}). 
Since some applications require it, we will also establish a ``density version'' of 
Theorem~\ref{thm:main}, where the elements of the large subspace \(U\subseteq 6A-6A\) 
admit not just one, but rather~\(\Omega(\alpha^{O(1)}|G|^{11})\) representations 
as an element of \(6A-6A\) (see Theorem~\ref{thm:52}). When inserted into recent 
work of Hosseini and Lovett on the bilinear Bogolyubov theorem~\cite{HoLo19},
this leads to a quantitative improvement from rank \(O(\log^{64+o(1)}(\alpha^{-1}))\)
to \(O(\log^8(\alpha^{-1}))\). A full statement to this effect is recorded as 
Theorem~\ref{thm:53}. 

\subsection*{Organisation}
Section~\ref{sec:prelim} serves the dual purposes of gathering some background 
material on Fourier analysis and entropies, and fixing our notation on these topics. 
Moreover, it states the key entropy inequality (Proposition~\ref{lem:mystery}).
While this result will only be proved in~\ssign\ref{sec:mystery}, we will already 
derive Theorem~\ref{thm:main} from it in~\ssign\ref{sec:proof}. We conclude 
with some remarks on generalisations to groups of bounded torsion, the density
version, and the bilinear Bogolyubov theorem in~\ssign\ref{sec:conc}. 
 
\section{Preliminaries}\label{sec:prelim}
\subsection{Fourier analysis}
Consider a finite abelian group \(G\) of order \(N\). Its {\it Pontryagin dual}, 
or {\it group of characters}, is the group \(\wh{G}\) of homomorphisms from~\(G\) 
into the unit circle~\({S^1\subseteq\CC}\) with pointwise multiplication. 
It is well known that \(G\) and \(\wh{G}\) are non-canonically isomorphic. 
The {\it Fourier transform} of a function \(f\colon G\lra\CC\) is the 
function \(\wh{f}\colon \wh{G}\lra \CC\) defined by 
\[
	\wh{f}(\gamma)=\sum_{x\in G}f(x)\,\overline{\gamma(x)}\,.
\]
For the inverse operation one uses the formula
\[
	f(x)=\frac 1N\sum_{\gamma\in\wh{G}} \wh{f}(\gamma)\, \gamma(x)\,.
\]
In particular, the transform \(f\lmt\wh{f}\) is an isomorphism between~\(\CC^G\) 
and \(\CC^{\wh{G}}\) as complex vector spaces. Their standard inner products are 
related by Plancherel's theorem, 
\[
	\sum_{x\in G}f(x)\overline{g(x)}
	=
	\frac 1N\sum_{\gamma\in\wh{G}} \wh{f}(\gamma) \overline{\wh{g}(\gamma)}\,,
\]
valid for all \(f, g\colon G\lra\CC\). In the special case \(f=g\), it reduces 
to Parseval's formula, 
\[
	\sum_{x\in G}|f(x)|^2=\frac 1N\sum_{\gamma\in\wh{G}} |\wh{f}(\gamma)|^2\,.
\]

The {\it convolution} of two functions \(f, g\colon G\lra\CC\) is denoted 
by \(f\star g\) and defined by 
\[
	(f\star g)(x)=\sum_{u\in G}f(u)g(x-u)
\]
for all \(x\in G\). The Fourier transform turns convolutions into pointwise products
and vice versa; more precisely, we have 
\[
	\wh{f\star g}=\wh{f}\cdot \wh{g} 
	\qquad \text{ and } \qquad 
	N\wh{fg}=\wh{f}\star\wh{g}
\]
for all \(f, g\colon G\lra\CC\).

For each real \(p\ge 1\), we define the {\it \(p\)-norm} of a function 
\(f\colon G\lra \CC\), without any nor\-mal\-i\-sa\-tion, by
\[
	\|f\|_p=\Bigl(\sum_{x\in G}|f(x)|^p\Bigr)^{1/p}\,.	
\]
Moreover, we set \(\|f\|_\infty=\max\bigl\{|f(x)|\colon x\in G\bigr\}\). 
For each \(x\in G\), translation by \(x\) is an automorphism of the function 
space \(\CC^G\) denoted by \(T_x\); explicitly, for each 
function \(f\colon G\lra \CC\), the translated function \(T_xf\colon G\lra \CC\) is 
defined by \((T_xf)(y)=f(x+y)\) for all \(y\in G\). One checks immediately that 
\(\wh{T_xf}(\gamma)=\gamma(x)\wh{f}(\gamma)\) holds for all \(\gamma\in \wh{G}\). 

Finally, for each function \(f\colon G\lra \CC\) and real \(\delta>0\), we define 
the {\it spectrum}
\[
	\Spec_\delta(f)
	=
	\bigl\{\gamma\in\wh{G}\colon \big|\wh{f}(\gamma)\big|\ge \delta \|f\|_1\bigr\}\,.
\]

The following lemma can be traced back to Chang's work~\cite{Chang02} on 
quantitative improvements in Ruzsa's proof of Freiman's theorem~\cite{Ruz94}. 

\begin{lemma}[Chang's spectral lemma]\label{lem:21} 
	If \(A\) denotes a subset of a binary vector space~\(G\) with density~\(\alpha>0\),
	then for each \(\delta>0\) the spectrum \(\Spec_\delta(\Ind_A)\) of its 
	characteristic function spans a subspace of \(\wh{G}\) whose dimension is at 
	most \(2\delta^{-2}\log(\alpha^{-1})\). \qed 
\end{lemma}

Strictly speaking, Chang deduces from Rudin's inequality a similar result on cyclic 
groups involving the concept of dissociated sets. Since then, generalisations
to arbitrary abelian groups and alternative proof routes have been discovered. 
The clean formulation above is taken from an article by Impagliazzo, Moore, 
and Russell~\cite{IMR14}, who discovered an approach based on entropy methods 
(see also~\cite{HL20}). By their very nature, such proofs also yield a weighted 
version we shall appeal to later. 

\begin{lemma}\label{lem:chang}
	For every nonnegative function \(f\colon G\lra\RR_{\ge 0}\) defined on a binary 
	vector space~\(G\) and every positive \(\delta\), the 
	subspace \(\langle\Spec_\delta(f)\rangle\) of \(\wh{G}\) has dimension at 
	most \(2\delta^{-2}\log(|G|\|f\|_\infty/\|f\|_1)\). \qed
\end{lemma}

Some arguments presented here become more transparent when one takes into account 
that for a binary vector space \(G\) the characters in \(\wh{G}\) are real-valued, 
which means that the Fourier transform sets up an isomorphism between \(\RR^G\) 
and \(\RR^{\wh{G}}\). In fact, no complex numbers are required for proving 
Theorem~\ref{thm:main}. However, this observation is quite unrelated to the true 
reason why we currently need characteristic~\(2\) for such a result on~\(6A-6A\). 

For further background on the use of Fourier analysis in additive combinatorics, 
we refer to Chapter~4 in the textbook of Tao and Vu~\cite{TV}. 
 
\subsection{Entropy}\label{subsec:entropy}
Recall that a {\it probability measure} on a finite nonempty set~\(G\) is a 
function \(p\colon G\lra [0, 1]\) satisfying \(\|p\|_1=1\). The {\it entropy} 
of~\(p\) is defined to be the sum 
\[
	\Hen(p)=\sum_{x\in \supp(p)}p(x)\log\frac{1}{p(x)}\,,
\]
where \(\supp(p)=\{x\in G\colon p(x)>0\}\) denotes the support of \(p\),
and the logarithm is natural. 
For notational reasons, it is slightly preferable to extend this sum over 
all \(x\in G\), while imagining~\({0\log\frac 10=0}\). By Jensen's inequality, 
the concavity of the logarithm immediately yields the trivial upper bound 
\[
	\Hen(p)\le \log |\supp(p)|\le \log |G|\,.
\]  
The only marginally less trivial application of concavity
\begin{equation}\label{eq:2232}
	\Hen(p)
	=
	2\sum_{x\in\supp(p)}p(x)\log\frac 1{\sqrt{p(x)}}     
	\le
	2\log \sum_{x\in G}\sqrt{p(x)}
\end{equation}
turns out to be surprisingly useful. 

Let us now return to the case that \(G\) is a finite abelian group. We will 
frequently exploit that the set of probability measures on~\(G\) is closed 
under taking convolutions. The entropy of a \(G\)-valued random variable is 
defined to be the entropy of its push-forward measure. Any two independent 
\(G\)-valued random variables~\(X\) and~\(Y\) satisfy
\[
	\Hen(X)\le \Hen(X+Y)\,.
\]
Furthermore, for any three independent \(G\)-valued random variables \(X\), \(Y\), 
and~\(Z\)
Madiman~\cite{Ma08}*{Theorem~I}, generalising earlier work of Kaimanovich and 
Vershik~\cite{KaVe83}*{Proposition~1.3}, obtained the submodularity inequality  
\[
	\Hen(X+Y+Z)+\Hen(X)\le \Hen(X+Y)+\Hen(X+Z)\,.
\]
We will later use the equivalent convolution versions 
\begin{align}
	\Hen(p) &\le \Hen(p\star q) \label{eq:1551}
	\intertext{ and }  
	\Hen(p\star q\star r)+\Hen(p) &\le \Hen(p\star q)+\Hen(p\star r) \label{eq:1552}
\end{align}
of these facts, which hold for any probability measures \(p\), \(q\), and~\(r\)
on \(G\). For reasons of completeness and in order to prepare a later argument, 
we would like to point out that both estimates are straightforward consequences 
of the concavity of the logarithm. Indeed,~\eqref{eq:1551} follows from 
\begin{align*}
	\Hen(p)-\Hen(p\star q)
	&=
	\sum_x\sum_y p(x)q(y)\log\frac{(p\star q)(x+y)}{p(x)} \\
	&\le
	\log\sum_x\sum_y q(y)\,(p\star q)(x+y)\le \log 1=0
\end{align*}
and~\eqref{eq:1552} from 
\begin{align*}
	&\hspace{-1em} \Hen(p\star q\star r)+\Hen(p)-\Hen(p\star q)-\Hen(p\star r) \\
	&=
	\sum_x\sum_y\sum_z p(x)q(y)r(z)\log
	\frac{(p\star q)(x+y)\,(p\star r)(x+z)}{p(x)\,(p\star q\star r)(x+y+z)} \\
	&\le 
	\log\sum_x\sum_y\sum_z
	\frac{q(y)\,r(z)\,(p\star q)(x+y)\,(p\star r)(x+z)}{(p\star q\star r)(x+y+z)} \\
	&=
	\log\sum_x\sum_y\sum_u
	\frac{q(y)\,r(u-x)\,(p\star q)(x+y)\,(p\star r)(u)}{(p\star q\star r)(y+u)} \\
	&=
	\log\sum_y\sum_u q(y)\,(p\star r)(u)\le \log 1=0\,,
\end{align*}
where we substituted \(x+z=u\). 

These inequalities will later be used to build a telescoping sum. It might be 
instructive to illustrate at this moment what kind of argument we have in mind. 
For some concrete probability measure \(h\) on \(\wh{G}\), we will look at the 
sequence of measures \(h_m=h^{\star m}\) defined by iterated convolutions, 
starting with the measure \(h_0\) concentrated on the trivial character. 
By~\eqref{eq:1551} the sequence of entropies \(\bigl(H(h_m)\bigr)_{m\in\NN_0}\) 
is nondecreasing and by~\eqref{eq:1552} the 
differences~\({\Delta_m=\Hen(h_{m+1})-\Hen(h_m)}\) form a nonincreasing sequence. 
For these reasons, given any natural number \(M\), the sum 
\(\sum_{m=0}^M (\Delta_m-\Delta_{m+1})=\Delta_0-\Delta_{M+1}\) can be bounded 
by~\(\Delta_0=\Hen(h)\) and the box principle yields some \(m\le M\) such 
that \(\Delta_m-\Delta_{m+1}\le \frac{\Hen(h)}{M+1}\). 

In the next section, we shall encounter a similar reasoning involving the 
following entropy inequality, whose proof we postpone to~\ssign\ref{sec:mystery}. 
Interestingly, working in characteristic~\(2\) suddenly matters. 

\begin{prop}\label{lem:mystery}
	Let \(f\colon G\lra\RR\) be a function 
	and \(q\), \(r\) two probability measures on a binary vector space \(G\). 
	If \(\wh{f}\ge 0\),
	and \(f\star f=(\sqrt{r}\star\sqrt{r})^3\),  
	then 
	\[
		1-\sum_{x, y\in G} f^2(x+y)\sqrt{q(x)q(y)}
		\le 
		\tfrac12\bigl(3\Hen(q\star r)-2\Hen(q)-\Hen(q\star r\star r\star r)\bigr)\,.
	\]
\end{prop}

For background reading on applications of entropy methods in combinatorics, we 
recommend the surveys by Wolf~\cite{W17} and Samotij~\cite{Sa26}, as well 
as Appendix A in the work of Gowers, Green, Manners, and Tao~\cite{GGMT25} 
resolving Marton's conjecture (polynomial Freiman) in binary vector spaces. 
 
\subsection{Energy} An {\it additive quadruple} in a subset \(A\) of a finite 
abelian group~\(G\) of order~\(N\) is a four-tuple \({(a_1, a_2, a_3, a_4)\in A^4}\) 
satisfying \(a_1+a_2=a_3+a_4\). The number of these quadruples is called the {\it energy} 
of \(A\) and denoted by \(\Eng(A)\). In terms of characteristic functions, we 
can write \(\Eng(A)=\|\Ind_A\star\Ind_{-A}\|^2_2\).
Taking into account that \(\wh{\Ind_A}\) and \(\wh{\Ind_{-A}}\) are complex 
conjugates of each other, we obtain 
\[
	\sum_{\gamma\in \wh{G}} \big|\wh{\Ind_A}(\gamma)\big|^4
	=
	\sum_{\gamma\in\wh{G}} \bigl(\wh{\Ind_A}(\gamma)\cdot\wh{\Ind_{-A}}(\gamma)\bigr)^2
	=
	\big\|\wh{\Ind_A\star\Ind_{-A}}\big\|_2^2
	=
	N\|\Ind_A\star\Ind_{-A}\|_2^2
	=
	N\Eng(A)\,.
\]
The trivial character contributes \(|A|^4\) to the left side, which leads us to 
the well known estimate 
\begin{equation}\label{eq:2203}
	\Eng(A)\ge \frac{|A|^4}{N}\,.
\end{equation}
Furthermore, the function 
\begin{equation}\label{eq:2314}
	h\colon \wh{G}\lra \RR_{\ge 0}\,, \qquad 
	\gamma\lmt  \frac{\big|\wh{\Ind_A}(\gamma)\big|^4}{N\Eng(A)}\,,
\end{equation}
which plays a prominent r\^{o}le in this article, is a probability 
measure on \(\wh{G}\). To bound its entropy, we calculate 
\begin{equation}\label{eq:2207}
	\sum_{\gamma\in\wh{G}} \sqrt{h(\gamma)}
	=
	\sum_{\gamma\in\wh{G}} \frac{\big|\wh{\Ind_A}(\gamma)\big|^2}{\sqrt{N \Eng(A)}} 
	=
	\sqrt{\frac{N|A|^2}{\Eng(A)}}
	\overset{\eqref{eq:2203}}{\le}
	\frac{N}{|A|}
\end{equation}
and appeal to~\eqref{eq:2232}, thereby arriving at
\begin{equation}\label{eq:1449}
	\Hen(h)\le 2\log\frac{N}{|A|}\,.
\end{equation}	

\subsection{A variant of Hölder's inequality}
We conclude this section with a well-known version of Hölder's
inequality for several functions. Since it seems reasonably short, we also 
include a three-line proof.  

\begin{fact}\label{f:1139}
	For all functions \(f_1, \dots, f_\ell\colon X\lra \RR_{\ge 0}\) from a finite 
	set \(X\) to the nonnegative reals, we have 
	\[
		\sum_{x\in X} \bigl(f_1(x)\cdots f_\ell(x)\bigr)^{1/\ell}
		\le
		\bigl(\|f_1\|_1\cdots \|f_\ell\|_1\bigr)^{1/\ell}\,.
	\]
\end{fact}

\begin{proof}
	If one of the functions vanishes identically, then both sides evaluate to zero. 
	Otherwise, we can normalise to \(\|f_1\|_1=\dots=\|f_\ell\|_1=1\). 
	Applying the AM-GM inequality to each summand, we see that the left side is 
	at most \(\frac1\ell\bigl(\|f_1\|_1+\dots+\|f_\ell\|_1\bigr)=1\).  
\end{proof}

\section{Finding a large subspace}\label{sec:proof} 
Let us briefly recall how previous work on the Bogolyubov problem in binary vector 
spaces constructed the desired high-dimensional subspaces. Throughout this discussion, 
we fix a binary vector space~\(G\) of cardinality \(N\) and a subset \(A\subseteq G\) 
of size \(|A|=\alpha N\). 

Adapting Bogolyubov's treatment of the integer 
case~\cite{Bo39}*{Lemma II} (see also Ruzsa's adjustment to cyclic 
groups~\cite{Ruz94}*{Lemma~2.1}), one looks at the 
spectrum \(S=\Spec_{\sqrt{\alpha}}(\Ind_A)\) and its ``orthogonal complement''
\(S^\perp=\bigl\{x\in G\colon \gamma(x)=1\text{ for all }\gamma\in S\bigr\}\). 
A short Fourier analytic computation discloses \(S^\perp\subseteq 2A-2A\) 
and Parseval's formula implies \(|S|\le \alpha^{-2}\). 
Therefore, \(2A-2A\) contains a subspace of codimension \(\alpha^{-2}\). 
Actually, the true codimension of the space we have just found is significantly 
smaller. This is because Chang's spectral lemma immediately yields an upper 
bound of \(2\alpha^{-1}\log(\alpha^{-1})\) on the dimension of the 
subspace \(\langle S\rangle\le \wh{G}\).

The next substantial improvement appears in Schoen's work on his nearly polynomial 
Freiman theorem~\cite{Sch11}. He constructs a huge subspace of \(3A-3A\), which
has the form \(S_\star^\perp\) for an appropriate spectrum \(S_\star=\Spec_\delta(X)\) 
of a carefully constructed dense subset \(X\subseteq A\). 
The inclusion \(S_\star^\perp\subseteq 3A-3A\) is enforced by the existence of a 
suitable set \(Y\subseteq A+A\) such that the joint energy \(E(X, Y)\) is a 
sufficiently large proportion of \(|X|^2|Y|\). In fact, the simultaneous construction 
of \(X\) and \(Y\) by means of an iterative combinatorial process is the main 
innovation of~\cite{Sch11}. Estimating the dimension of \(\langle S_\star\rangle\) 
by Chang's spectral lemma and optimising the parameters, one arrives at 
\(\codim(S_\star^\perp)\le \exp\bigl(O\bigl(\sqrt{\log(2\alpha^{-1})}\bigr)\bigr)\).

The first quasipolynomial bounds on Bogolyubov's lemma are due to  
Sanders~\cite{San12}. Roughly speaking, he used the almost periodicity 
results of Croot and Sisask~\cite{CrSi10} to obtain, for any given 
natural number~\(k\), an auxiliary set \(X\subseteq A\) of size 
\[
	|X|\gg \exp\bigl(-O(k^2\log^2(2\alpha^{-1}))\bigr)|A|
\]
with \(kX\subseteq 2A-2A\). For \(k\sim \log(2\alpha^{-1})\) Fourier analysis 
and Chang's spectral lemma then yield a subspace of \(2A-2A\) whose codimension 
is \(O(\log^4(2\alpha^{-1}))\). We refer to Wolf's survey~\cite{Wolf15} for an 
excellent exposition of these ideas.

Schoen's secret manuscript proposes to strengthen the approach of~\cite{Sch11} 
by suggesting a new mechanism for finding auxiliary sets \(T\subseteq A\) 
and \(P\subseteq A-A\) with~\({E(T, P)\ge \frac 14|T|^2|P|}\). If such sets 
can be found with \(|T|\gg \exp\bigl(-O(\log^2(2\alpha^{-1}))\bigr)|A|\), then 
the usual sort of argument would show that \(\Spec_{1/3}(\Ind_T)^\perp\) 
is a subspace of \(3A-3A\) of the desired codimension~\(O(\log^2(2\alpha^{-1}))\). 
One may think of the letters \(T\) and \(P\) as meaning ``translations'' 
and ``popular differences'', which over time evolved to ``preferred differences''. 
Most of the work was expected to concern the existence of a promising set \(P\) and 
the hope was that among various candidates there was always a successful one. 
Finding a corresponding set \(T\) was then supposed to be achievable by applying
a suitable Croot-Sisask type result to~\(A\) and~\(P\).  

Here we slightly deviate from this plan by constructing, instead of a 
set \(P\subseteq A-A\), a probability measure~\(p\) on~\(G\) 
with \(\|p\|_\infty\le \exp\bigl(O(\log^2(\alpha^{-1}))\bigr)N^{-1}\); 
similarly, instead of a suitable subset \(T\subseteq A\), we exhibit a 
probability measure~\(t\) on~\(G\) supported on~\({3A-3A}\). 
Perhaps interestingly,~\(t\) will only depend on~\(A\), but not on~\(p\). 
For~\(p\) we will explore~\(O(\log(\alpha^{-1}))\) candidates and an argument 
based on Proposition~\ref{lem:mystery} shows that at least one of them works. 

Keeping in mind that, up to normalisation, joint energy is the square of 
the \(2\)-norm of the convolution, we will achieve 
\(\big\|p\star \sqrt{t}\big\|^2_2\ge \frac 12+\Omega(1)\).
Before we proceed to the construction of such measures, we record the reason 
why having them would suffice. 

\begin{lemma}\label{lem:31}
	If for some \(\eps>0\) we have probability measures \(p\) and \(t\) on \(G\) 
	such that~\(t\) is supported on \(3A-3A\) 
	and \(\big\|p\star \sqrt{t}\big\|^2_2\ge \frac 12+\eps\),
	then \(6A-6A\) contains a subspace whose codimension is at 
	most \(\eps^{-1}\log(N\|p\|_\infty)\). 
\end{lemma}

\begin{proof}
	Let \(f\colon G\lra \RR_{\ge 0}\) be the function \(f=\sqrt{t}\).
	By subtracting 
	\[
		\sum_{\gamma\in\wh{G}}|\wh{f}(\gamma)|^2|\wh{p}(\gamma)|^2
		=
		\big\|\wh{p\star f}\big\|^2_2
		=
		N\|p\star f\|^2_2
		\ge 
		\bigl(\tfrac 12+\eps\bigr)N
	\]
	from \(\sum_{\gamma\in\wh{G}}|\wh{f}(\gamma)|^2=N\|f\|^2_2=N\|t\|_1=N\),
	we obtain
	\[
		\sum_{\gamma\in\wh{G}}|\wh{f}(\gamma)|^2\bigl(1-|\wh{p}(\gamma)|^2\bigr)
		\le 
		\bigl(\tfrac 12-\eps\bigr)N\,.
	\]
	
	Since for each character \(\gamma\) not belonging to the 
	spectrum \(S=\Spec_{\sqrt{2\eps}}(p)\) the second factor is strictly 
	larger than \(1-2\eps\), this leads to
	\begin{equation}\label{eq:2141}
		\sum_{\gamma\not\in S}|\wh{f}(\gamma)|^2
		<
		\tfrac 12N\,.
	\end{equation}
	
	As we shall check below, this estimate implies 
	\(S^\perp\subseteq \supp(f)-\supp(f)\subseteq 6A-6A\).  Together with the bound 
	\(\dim(\langle S\rangle)\le \eps^{-1}\log(N \|p\|_\infty)\), which follows 
	from Lemma~\ref{lem:chang}, this will conclude the proof of our lemma. 
	
	Now consider any vector \(x\in S^\perp\). 
	Owing to \(\wh{(T_xf-f)}(\gamma)=\bigl(\gamma(x)-1\bigr)\wh{f}(\gamma)\), 
	Parseval's formula yields
	\begin{align*}
		\big\|T_x f-f\big\|_2^2
		&=
		N^{-1}\sum_{\gamma\in \wh{G}} \bigl|\gamma(x)-1\big|^2\, |\wh{f}(\gamma)|^2\,.
		\intertext{As characters \(\gamma\in S\) contribute nothing to the right side,
		we can deduce} 
		\big\|T_x f-f\big\|_2^2
		&\le 
		4N^{-1}\sum_{\gamma\not\in S} |\wh{f}(\gamma)|^2
		\overset{\eqref{eq:2141}}{<}2\,.
	\end{align*}
	
	In view of \(\|f\|_2=\|T_xf\|_2=1\), this means that the functions \(f\) 
	and \(T_xf\) cannot be orthogonal, which in turn 
	discloses \(x\in\supp(f)-\supp(f)\). 
\end{proof}

We now complete the reduction of the main result to the entropy estimate announced 
in the previous section. 

\begin{proof}[Proof of Theorem~\ref{thm:main} assuming Proposition~\ref{lem:mystery}]
	Setting \(L=\log(\alpha^{-1})\)
	we plan to exhibit two probability measures~\(p\) and~\(t\) on \(G\) satisfying
	the conditions of Lemma~\ref{lem:31} for \(\eps=\frac 14\) 
	and \(N\|p\|_\infty\le \exp(45L^2)\). This will prove that there is indeed 
	a subspace of \(6A-6A\) whose codimension is at most \(180L^2\). 
	Parseval's formula translates
	the bound \(\big\|p\star \sqrt{t}\big\|^2_2\ge \frac 34\) we need to achieve to 
	\[
		\tfrac34 N
		\le 
		\big\|\wh{p\star \sqrt{t}}\big\|^2_2
		=
		\sum_{\gamma\in \wh{G}} \big|\wh{p}(\gamma)\big|^2 \, 
		\Big|\wh{\sqrt{t}}(\gamma)\Big|^2\,.
	\]
	Since we are surely going to have \(\|\wh{\sqrt{t}}\|^2_2=N\|t\|_1=N\), 
	the Cauchy-Schwarz inequality tells us that it suffices to arrange 
	\begin{equation}\label{eq:1547}
		\tfrac12 \sqrt{3} N\le \sum_{\gamma\in \wh{G}} \big|\wh{p}(\gamma)\big| \, 
		\Big|\wh{\sqrt{t}}(\gamma)\Big|^2\,.	
	\end{equation}
	
	Both \(p\) and \(t\) will be somewhat related to the measure \(h\) on \(\wh{G}\) 
	introduced in~\eqref{eq:2314}.
	
	\smallskip
	
	\noindent {\bf The choice of \(t\)}.
  	With an eye towards applying Proposition~\ref{lem:mystery} in \(\wh{G}\) we want 
	to determine~\(t\) in such a manner that the function \(f=\sqrt{t/N}\) satisfies 
	\begin{equation}\label{eq:0033}
		\wh{f}\star\wh{f}=(\sqrt{h}\star\sqrt{h})^3\,.
	\end{equation}
	Notice that on the trivial character both sides of this equality evaluate 
	to~\(1\), so we are aiming at the ``correct'' normalisation of \(f\). Owing to 
	\[
		h=\frac{|\wh{\Ind_A}|^4}{N\Eng(A)}
		=
		\frac{\big|\wh{\Ind_A\star\Ind_{-A}}\big|^2}{NE(A)}\,,
	\]
	the probability measure 
	\[
		s\colon G\lra \RR_{\ge 0}\,, 
		\qquad 
		s(x)=\frac{(\Ind_A\star\Ind_{-A})^2(x)}{E(A)}
	\]
	on \(G\) satisfies \(\wh{\sqrt{s}}=\sqrt{Nh}\) and, consequently, 
	\(\wh{s}=N^{-1} \wh{\sqrt{s}}\star \wh{\sqrt{s}}=\sqrt{h}\star \sqrt{h}\).
	Now setting		
	\[
		t=s\star s\star s
	\]
	we can run the same arguments backwards and conclude that the function 
	\(f=\sqrt{t/N}\) solves 
	\(\wh{f}\star\wh{f}=N\wh{f^2}=\wh{t}=\wh{s}^3=(\sqrt{h}\star\sqrt{h})^3\). 
	Since the support of \(s\) is \(A-A\), the support of~\(t\) is indeed~\(3A-3A\).
	Besides satisfying~\eqref{eq:0033}, there is also a more intrinsic reason why \(t\) 
	is a fairly natural measure on \(3A-3A\) in the current context.
	We shall return to this issue in~\ssign\ref{subsec:density}. 
	
	Our intended application of Proposition~\ref{lem:mystery} to~\(\wh{G}\), \(\wh{f}\),
	and~\(h\) here instead of~\(G\), \(f\), and~\(r\) there requires us to 
	check \(\wh{\wh{f}}\ge 0\). 
	To this end, we recall that there is a canonical isomorphism between \(G\) and 
	\(\wh{\wh{G}}\), which can be treated as an equality by identifying each~\(x\) 
	in~\(G\) with the character \(\gamma\lmt \gamma(x)\) in \(\wh{\wh{G}}\). 
	With this convention in place, the Fourier inversion formula 
	shows \(\wh{\wh{f}}=N\overline{f}\ge 0\).
	
	\smallskip
	
	\noindent
	{\bf The candidates for \(p\).} Due to~\(\frac12\sqrt{3}<\frac{13}{15}\) 
	and \(f=\sqrt{t/N}\), the necessary condition~\eqref{eq:1547} would be 
	implied by
	\begin{equation}\label{eq:1553}
		1-\sum_{\gamma\in\wh{G}} \big|\wh{f}(\gamma)\big|^2\,\big|\wh{p}(\gamma)\big|
		\le
		\tfrac{2}{15}\,.
	\end{equation}
	So, to summarise the discussion up to this point, 
	it suffices to find a probability measure \(p\) on \(G\) such 
	that~\(N\|p\|_\infty\le \exp(45L^2)\) and~\eqref{eq:1553} hold. 
	
	To this end, we define for every natural number~\(m\) the iterated 
	convolution 
	\[
		h_m=h^{\star m}=\underbrace{h\star \dots \star h}_{m \text{ factors}}
	\]
	and consider the candidate~\(p_m\) satisfying 
	\begin{equation}\label{eq:2224}
		\wh{p_m}=\sqrt{h_m}\star\sqrt{h_m}\,.
	\end{equation}
	The existence of some such function \(p_m\colon G\lra \RR\) is guaranteed by
	the inverse Fourier transform. In order to check that \(p_m\) is nonnegative,
	we look at the real\footnote[1]{For a general abelian group \(G\) rather than 
	a binary vector space, it is still true that~\(\rho_m\) is real. This is 
	because~\(h\) and, hence, also~\(\sqrt{h_m}\) is symmetric in the sense 
	of taking the same real value on pairs of conjugate characters.}function \(\rho_m\) 
	determined by \(\wh{\rho_m}=\sqrt{Nh_m}\) and observe \(p_m=\rho_m^2\).
	
	Together with \(\|p_m\|_1=\|\rho_m\|_2^2=N^{-1}\|\wh{\rho_m}\|_2^2=\|h_m\|_1=1\),
	this shows that \(p_m\) is indeed a probability measure on \(G\). Since the 
	Fourier inversion formula yields 
	\[
		\rho_m(x)
		=
		N^{-1/2}\sum_{\gamma\in G} \sqrt{h_m(\gamma)}\, \gamma(x)\,,
	\]
	we have 
	\[
	N\|p_m\|_\infty
	=
	N\|\rho_m\|^2_\infty
	\le
	\big\|\sqrt{h_m}\big\|^2_1
	\le
	\big\|\sqrt{h}\big\|^{2m}_1
	\overset{\eqref{eq:2207}}{\le}	
	\alpha^{-2m}=\exp(2mL)\,. 
	\]
	
	Thus all candidates \(p_m\) with~\(m\le \frac{45}2L\) are sufficiently 
	uniform for our purposes and it remains to argue that for some 
	nonnegative \(m\le \frac{45}2L\) the estimate~\eqref{eq:1553} holds 
	for~\(p_m\) in place of~\(p\). 

	\smallskip
	
	\noindent
	{\bf Final decision.} Owing to~\eqref{eq:2224} the requirement we want to 
	meet for some \(p=p_m\) rewrites as 
	\[
		1-\sum_{\gamma, \delta\in\wh{G}}|\wh{f}(\gamma\delta)|^2
		\sqrt{h_m(\gamma)h_m(\delta)}\le \tfrac{2}{15}\,.
	\]
	By Proposition~\ref{lem:mystery} applied in \(\wh{G}\) to \(\wh{f}\), \(h_m\),
	and \(h\) here in place of \(f\), \(q\), and \(r\) there this would follow from 
	\begin{equation}\label{eq:2255}
		3\Hen(h_{m+1})-2\Hen(h_m)-\Hen(h_{m+3})\le \tfrac{4}{15}\,.
	\end{equation}
	
	Let us now recall from~\ssign\ref{subsec:entropy} that the 
	differences \(\Delta_m=\Hen(h_{m+1})-\Hen(h_m)\) are nonnegative and nonincreasing. 
	Therefore, for each natural number \(M\) we have 
	\begin{align*}
		\sum_{m=0}^M \bigl(3\Hen(h_{m+1})-2\Hen(h_m)-\Hen(h_{m+3})\bigr)
		&=
		\sum_{m=0}^M \bigl(2\Delta_m-\Delta_{m+1}-\Delta_{m+2}\bigr) \\
		&\le
		2\Delta_0+\Delta_1
		\le 
		3\Delta_0
		=
		3\Hen(h)
		\overset{\eqref{eq:1449}}{\le}
		6L\,.
	\end{align*}
	In particular, for \(M=\lfloor \frac{45}2L\rfloor\) the box principle yields 
	some \(m\le \frac{45}2L\) exemplifying~\eqref{eq:2255}. 
\end{proof}
 
\section{The entropy inequality}\label{sec:mystery}

This section is dedicated to the proof of Proposition~\ref{lem:mystery}. We hope 
to shed some light onto the question how the assumption of having 
characteristic \(2\) really enters the argument by presenting a generalisation 
to groups of bounded torsion. Such an estimate can be employed to extend 
Theorem~\ref{thm:main} to this class of groups (see Theorem~\ref{thm:51}).
It turns out that only one step in the entire proof depends on the exponent of~\(G\).  

Given a function \(f\colon G\lra \CC\) defined on an abelian group \(G\), we will 
denote the map \(x\longmapsto f(-x)\) by \(f_-\). If \(f_-=\overline{f}\), we call \(f\)
{\it symmetric}. This is equivalent to \(\wh{f}\) being real-valued. 
If \(\ell G=0\) holds for some natural number \(\ell\), then \(G\) is said to be 
an {\it \(\ell\)-torsion group.} The special case \(\ell=2\) of the following result 
agrees with Proposition~\ref{lem:mystery}.

\begin{prop}\label{lem:ell-mystery} 
	Given an \(\ell\)-torsion group \(G\), let \(f\colon G\lra\RR\) be a function 
	and let \(q\), \(r\) be two probability measures on \(G\). If \(\wh{f}\ge 0\),
	\(f\star f_-=(\sqrt{r}\star\sqrt{r_-})^{\ell+1}\), and \(q\) is symmetric,  
	then 
	\[
		1-\sum_{x, y\in G} f^2(x+y)\sqrt{q(x)q(y)}
		\le 
		\tfrac1\ell\bigl((\ell+1)\Hen(q_1)-\ell\Hen(q)-\Hen(q_{\ell+1})\bigr)\,,
	\]
	where \(q_1=q\star r\) and \(q_{\ell+1}=q\star r^{\star (\ell+1)}\). 
\end{prop}

We decompose the proof into two major steps neither of which 
requires an additional assumption on the abelian group \(G\). 
Yet they only fit together coherently when \(G\) is an \(\ell\)-torsion group. 
The first part of the argument establishes a bilinear inequality that explains 
how the relation between \(f\) and \(r\) is going to be used.  

Henceforth, elements of \(G^{\ell+1}\) will be written  
as finite sequences \(\seq{x}=(x_1, \dots, x_{\ell+1})\).
For a function \(r\) defined on \(G\) we use the product convention
\(r(\seq{x})=\prod_{i=1}^{\ell+1} r(x_i)\) and, similarly, we set 
\(r(u+\seq{x})=\prod_{i=1}^{\ell+1} r(u+x_i)\). 
 
\begin{lemma}\label{lem:BCS}
	Let \(f\colon G\lra \RR\) with \(\wh{f}\ge 0\) and \(r\colon G\lra\RR_{\ge 0}\) 
	be two functions defined on a finite abelian group \(G\), and let~\(\ell\) 
	be a positive integer. 
	If \(f\star f_-=(\sqrt{r}\star\sqrt{r_-})^{\ell+1}\), then for all 
	functions \(q\colon G\lra\RR\) and \(\alpha\colon G^{\ell+1}\lra \RR\) we have 
	\[
		\Bigl(\sum_{x, y} f^2(x-y) q(x)q(y)\Bigr)
		\Bigl(\sum_{u, \seq{x}} r(u+\seq{x})\alpha^2(\seq{x})\Bigr)
		\ge
		\Bigl(\sum_{u, \seq{x}} r(u+\seq{x})q(u)\alpha(\seq{x})\Bigr)^2\,.
	\] 
\end{lemma}

Essentially, the plan is to shrink the second factor on the left side by means of 
Bessel's inequality, thereby creating an instance of the Cauchy-Schwarz inequality. 

\begin{proof}[Proof of Lemma~\ref{lem:BCS}]
	Setting \(M(u, \seq{x})=\sqrt{r(u+\seq{x})}\) for all \(u\in G\) 
	and \(\seq{x}\in G^{\ell+1}\), we have 
	\begin{align*}
		\sum_{\seq{x}}M(u, \seq{x})M(v, \seq{x})
		&=
		\Bigl(\sum_{x}\sqrt{r(u+x)r(v+x)}\Bigr)^{\ell+1}
		=
		(\sqrt{r}\star\sqrt{r_-})^{\ell+1}(u-v) \\
		&=
		(f\star f_-)(u-v)
		=
		\sum_{w}f(u+w)f(v+w)
	\end{align*}
	for all \(u, v\in G\). Thus, if for each fixed \((\ell+1)\)-tuple \(\seq{x}\) 
	we denote the Fourier transform of the function \(M(\cdot, \seq{x})\) 
	by \(A(\cdot, \seq{x})\), then 
	\begin{align}
		\sum_{\seq{x}} A(\gamma, \seq{x}) \, \overline{A(\delta, \seq{x})}
		&=
		\sum_{u, v}\sum_{\seq{x}} M(u, \seq{x}) \, M(v, \seq{x}) \,
			\overline{\gamma(u)} \, \delta(v) \notag \\
		&=
		\sum_{u, v, w} f(u+w) \, f(v+w) \, \overline{\gamma(u)} \, \delta(v) \notag \\
		&=
		\sum_{u, v} f(u) \, f(v) \, \overline{\gamma(u)} \, \delta(v) 
			\sum_{w} (\gamma\overline{\delta})(w) \notag \\
		&=
		\begin{cases}
			N|\wh{f}(\gamma)|^2 & \text{ if } \gamma=\delta \cr
			0 & \text{ otherwise, }
		\end{cases}
		\label{eq:1156}
	\end{align}
	where, as usual, \(N=|G|\). 
	In particular, the vectors 
	\(\bigl(A(\gamma, \seq{x})\bigr)_{\seq{x}\in G^{\ell+1}}\in \CC^{G^{\ell+1}}\)
	are mutually orthogonal, although their lengths will in general differ. 
	
	We address this issue by defining a new function 
	\(A_0\colon \wh{G}\times G^{\ell+1}\lra\CC\) such that 
	\begin{equation}\label{eq:1148} 
		A(\gamma, \seq{x})=\wh{f}(\gamma)\, A_0(\gamma, \seq{x})
	\end{equation}
	holds for all \(\gamma\in \wh{G}\) and \(\seq{x}\in G^{\ell+1}\) and 
	\begin{equation}\label{eq:1149}
		\sum_{\seq{x}} A_0(\gamma, \seq{x}) \, \overline{A_0(\delta, \seq{x})}
		=
		\begin{cases}
			N & \text{ if } \gamma=\delta \cr
			0 & \text{ otherwise}
		\end{cases}
	\end{equation}
	for all \(\gamma, \delta\in \wh{G}\). Notice that for \(\gamma\in\supp(\wh{f})\), 
	equation~\eqref{eq:1148} determines all values \(A_0(\gamma, \seq{x})\) uniquely 
	and all instances of~\eqref{eq:1149} with \(\gamma, \delta\in \supp(\wh{f})\) 
	follow from~\eqref{eq:1156}. 
	
	So it remains to choose the values of \(A_0(\gamma, \seq{x})\) 
	with \(\gamma\not\in\supp(\wh{f})\). In this case,~\eqref{eq:1156} informs us 
	that \(A(\gamma, \seq{x})=\wh{f}(\gamma)=0\), which means that~\eqref{eq:1148}
	is automatically satisfied. Thus it suffices to extend the already defined 
	orthogonal system
	\(\bigl(A_0(\gamma, \seq{x})\bigr)_{\seq{x}\in G^{\ell+1}}\in \CC^{G^{\ell+1}}\)
	indexed by the characters \(\gamma\in \supp(\wh{f})\) to an orthogonal system with 
	index set~\(\wh{G}\) consisting of vectors with length \(\sqrt{N}\). 
	Because of \(|\wh{G}|\le |G|^{\ell+1}=\dim(\CC^{G^{\ell+1}})\), this is 
	straightforward.
	
	Having thereby defined \(A_0\), we determine the function 
	\(M_0\colon G\times G^{\ell+1}\lra \CC\) in such a manner that for 
	each \(\seq{x}\in G^{\ell+1}\) the Fourier transform of \(M_0(\cdot, \seq{x})\)
	is \(A_0(\cdot, \seq{x})\). As a consequence of~\eqref{eq:1149}, we find 
	\[
		\sum_{\seq{x}} M_0(u, \seq{x}) \, \overline{M_0(v, \seq{x})}
		=
		\begin{cases}
			1 & \text{ if } u=v \cr
			0 & \text{ otherwise}
		\end{cases}
	\]
	for all \(u, v\in G\). For this orthonormal system and every vector 
	\(\beta\colon G^{\ell+1}\lra \RR\), Bessel's inequality asserts 
	\begin{equation}\label{eq:1228}
		\sum_v \Big|\sum_{\seq{x}} M_0(v, \seq{x}) \beta(\seq{x})\Big|^2
		\le
		\sum_{\seq{x}} \beta^2(\seq{x})\,.
	\end{equation}
	
	After these extensive preparations, we direct our attention to the inequality 
	claimed in the lemma. Let \(L_f\), \(L_\alpha\) denote the two factors on the 
	left side and \(R\) the sum whose square appears on the right side. 
	Simple calculations disclose 
	\begin{align*}
		L_f
		&=
		N^{-2} \sum_{\gamma, \delta} \wh{f}(\gamma) \, \wh{f}(\delta) \,
			|\wh{q}(\gamma\delta)|^2 
	\intertext{ as well as }
		R
		&=
		N^{-2} \sum_{\gamma, \delta} \wh{f}(\gamma) \wh{f}(\delta)
			B(\gamma, \delta) \overline{\wh{q}(\gamma\delta)}\,,
	\intertext{ where }
		B(\gamma, \delta)
		&=
		\sum_{\seq{x}} \alpha(\seq{x}) A_0(\gamma, \seq{x})A_0(\delta, \seq{x})\,.
	\end{align*}
	By virtue of~\(\wh{f}\ge 0\), the Cauchy-Schwarz inequality reduces our claim to 
	\[
		L_\alpha
		\ge 
		N^{-2} \sum_{\gamma, \delta} \wh{f}(\gamma) \wh{f}(\delta) 
		\big|B(\gamma, \delta)\big|^2\,.
	\]

	To verify this, we start from 
	\(L_\alpha=\sum_u\sum_{\seq{x}} \bigl(M(u, \seq{x})\alpha(\seq{x})\bigr)^2\) 
	and apply~\eqref{eq:1228} for each \(u\in G\) individually to the function 
	\(\seq{x}\lmt M(u, \seq{x})\alpha(\seq{x})\) here in place of \(\beta\) there. 
	By adding up the results and performing another routine Fourier analytic 
	computation, we obtain 
	\[
		L_\alpha
		\ge
		\sum_u \sum_v 
		\Big|\sum_{\seq{x}} \alpha(\seq{x})M(u, \seq{x}) M_0(v, \seq{x})\Big|^2
		=
		N^{-2} \sum_{\gamma, \delta} |\wh{f}(\gamma)|^2\,  
		\big|B(\gamma, \delta)\big|^2\,. 
	\]
	Combined with the fact that \(B(\gamma, \delta)\) is symmetric in \(\gamma\) 
	and \(\delta\), this leads to
	\[
		L_\alpha 
		\ge
		N^{-2} \sum_{\gamma, \delta} 
		\tfrac12\bigl(|\wh{f}(\gamma)|^2+|\wh{f}(\delta)|^2\bigr)
		\big|B(\gamma, \delta)\big|^2
		\ge
		N^{-2} \sum_{\gamma, \delta} \wh{f}(\gamma) \wh{f}(\delta) 
		\big|B(\gamma, \delta)\big|^2\,. \qedhere
	\]
\end{proof}

With \(q\) replaced by \(\sqrt{q}\), we are going to apply the previous lemma  
to the particular function
\[
	\alpha(\seq{x})
	=
	\biggl(\frac{q_1(\seq{x})}{q_{\ell+1}\bigl(\sigma(\seq{x})\bigr)}
		\biggr)^{1/2\ell}\,,
\]
where \(q_1\), \(q_{\ell+1}\) are the expected convolutions 
and \(\sigma\colon G^{\ell+1}\lra G\) refers to the summation function
\(\sigma(\seq{x})=x_1+\dots+x_{\ell+1}\). Roughly speaking, this will tell 
us that \(L_f\) is large provided that \(L_\alpha\) is small and \(R\) is large. 
Here are the required bounds on the latter two quantities.  

\begin{lemma}\label{lem:43}
	Given two probability measures \(q\) and \(r\) on a finite abelian group~\(G\), 
	define \(q_i=q\star r^{\star i}\)
	for every natural number \(i\) and set 
	\(Z=\bigl\{(u, \seq{x})\in G\times G^{\ell+1}\colon 
	u+\sigma(\seq{x})\in\supp(q_{\ell+1})\bigr\}\). Then the function 
	\[
		\beta\colon Z\lra\RR_{\ge 0}\,, \qquad
		(u, \seq{x})\longmapsto 
		\biggl(\frac{q_1(u+\seq{x})}{q_{\ell+1}(u+\sigma(\seq{x}))}\biggr)^{1/2\ell}
	\]
	and the number 
	\[
		\delta=\tfrac 1{2\ell}\bigl((\ell+1)H(q_1)-\ell\Hen(q)-\Hen(q_{\ell+1})\bigr)
	\]
	fulfill
	\[
		\sum_{(u, \seq{x})\in Z} \sqrt{q(u)}\, r(\seq{x})\, \beta(u, \seq{x})
		\ge
		e^{-\delta} 
		\quad \text{ as well as } \quad 
		\sum_{(u, \seq{x})\in Z} r(\seq{x})\,\beta^2(u, \seq{x})\le 1\,.
	\]
\end{lemma} 

\begin{proof}
Since the product set 
\(
	Z'=\supp(q)\times \supp(r)^{\ell+1}
\)
is a subset of~\(Z\) and pairs \((u, \seq{x})\) in~\({Z\sm Z'}\) contribute 
nothing to the left side \(L\), we have 
\[
	L=\sum_{(u, \seq{x})\in Z'} \sqrt{q(u)}\, r(\seq{x})\, \beta(u, \seq{x})
\]
Arguing as in the proof of the submodularity estimate in~\ssign\ref{subsec:entropy},
we now leverage the concavity of the logarithm and find
\[
	\log L
	\ge 
	\sum_{(u, \seq{x})\in Z'} q(u)r(\seq{x})
		\log\frac{\beta(u, \seq{x})}{\sqrt{q(u)}}
	=
	-\delta\,,
\]
whence \(L\ge e^{-\delta}\).

Having thereby proved the first estimate, we set 
\[
	Z_t
	=
	\bigl\{(u, \seq{x})\in G\times G^{\ell+1}\colon u+\sigma(\seq{x})=t\bigr\}
\]
for every \(t\in G\) and contend 
\begin{equation}\label{eq:2306}
	\sum_{(u, \seq{x})\in Z_t} r(\seq{x})q_1(u+\seq{x})^{1/\ell}
	\le 
	q_{\ell+1}(t)^{(\ell+1)/\ell}\,.
\end{equation}
Dividing this for each \(t\in\supp(q_{\ell+1})\) by \(q_{\ell+1}(t)^{1/\ell}\) 
and adding up the results, we obtain the desired inequality. 
In order to establish~\eqref{eq:2306}, we set
\[
	A_m
	=
	\sum_{\seq{x}\in G^m} r(\seq{x})\,
	q_{\ell+1-m}\bigl(t-\sigma(\seq{x})\bigr)^{(\ell+1-m)/\ell} 
	\prod_{i=1}^m q_{\ell+2-m}\bigl(t-\sigma(\seq{x})+x_i\bigr)^{1/\ell}
\]
for every nonnegative \(m\le \ell+1\). In particular, 
\(A_0=q_{\ell+1}(t)^{(\ell+1)/\ell}\) 
and \(A_{\ell+1}\) is the left side of~\eqref{eq:2306}. 
Thus it suffices to show 
\[
	A_{\ell+1}\le A_\ell\le \dots \le A_1\le A_0\,.
\]
For each nonnegative \(m\le \ell\), the proof of \(A_{m+1}\le A_m\) 
begins by writing \(A_{m+1}\) as a sum over all pairs 
\((\seq{x}, x_{m+1})\in G^m\times G\). This leads to
\[
	A_{m+1}
	=
	\sum_{\seq{x}\in G^m} r(\seq{x}) q_{\ell+1-m}\bigl(t-\sigma(\seq{x})\bigr)^{1/\ell}
	\sum_{x_{m+1}\in G} g(x_{m+1}, \seq{x})^{(\ell-m)/\ell} 
	\prod_{i=1}^m h_i(x_{m+1}, \seq{x})^{1/\ell}\,,
\]
where 
\begin{align*}
	g(x_{m+1}, \seq{x})&=r(x_{m+1})\, q_{\ell-m}\bigl(t-\sigma(\seq{x})-x_{m+1}\bigr)
	\intertext{and } 
	h_i(x_{m+1}, \seq{x})&= r(x_{m+1})\, 
	q_{\ell+1-m}\bigl(t-\sigma(\seq{x})+x_i-x_{m+1}\bigr)\,.
\end{align*}
Now we apply for each \(m\)-tuple \(\seq{x}\in G^m\) Fact~\ref{f:1139} to \(\ell-m\) copies of the 
function \(g(x_{m+1}, \seq{x})\) and to the \(m\) functions \(h_i(x_{m+1}, \seq{x})\). Since
\begin{align*}
	\|g(\cdot, \seq{x})\|_1&=\sum_{x_{m+1}\in G} g(x_{m+1}, \seq{x})=q_{\ell+1-m}\bigl(t-\sigma(\seq{x})\bigr)
	\intertext{and }  
	\|h_i(\cdot, \seq{x})\|_1&=\sum_{x_{m+1}\in G} h_i(x_{m+1}, \seq{x})=
		q_{\ell+2-m}\bigl(t-\sigma(\seq{x})+x_i\bigr)\,,
\end{align*}
we thereby obtain the desired estimate \(A_{m+1}\le A_m\).
\end{proof}

\begin{proof}[Proof of Proposition~\ref{lem:ell-mystery}]
	By applying Lemma~\ref{lem:BCS} to \(\sqrt{q}\) instead of \(q\) and to the 
	function \(\alpha\colon G^{\ell+1}\lra \RR_{\ge 0}\) defined by 
	\[
		\alpha(\seq{x})
		=
		\begin{cases}
			\bigl(\frac{q_1(\seq{x})}{q_{\ell+1}(\sigma(\seq{x}))}
		\bigr)^{1/2\ell} & \text{ if } \sigma(\seq{x})\in \supp(q_{\ell+1}) \cr
		0 & \text{ else,} 
		\end{cases}
	\]
	we conclude \(L_fL_\alpha\ge R^2\), where 
	\[
		L_f=\sum_{x, y} f^2(x-y) \sqrt{q(x)q(y)}\,, 
		\qquad
		L_\alpha=\sum_{u, \seq{x}} r(u+\seq{x})\alpha^2(\seq{x})\,,
	\]
	and
	\[
		R=\sum_{u, \seq{x}} r(u+\seq{x})\sqrt{q(u)}\alpha(\seq{x})\,.
	\] 
	The assumption that~\(q\) be symmetric implies
	\[
		L_f=\sum_{x, y} f^2(x+y) \sqrt{q(x)q(y)}
		\quad \text{ and } \quad
		R=\sum_{u, \seq{x}} r(\seq{x})\sqrt{q(u)}\alpha(u+\seq{x})\,.
	\]
	
	Now let \(Z\), \(\beta\), and \(\delta\) be defined as in Lemma~\ref{lem:43}. 
	The main point is that \(\ell G=0\) implies \((\ell+1)u=u\) and, 
	therefore, \(\beta(u, \seq{x})=\alpha(u+\seq{x})\) for all \((u, \seq{x})\in Z\). 
	Thus, we obtain
	\[
		L_\alpha
		=
		\sum_{u, \seq{x}} r(\seq{x}) \alpha^2(u+\seq{x})
		=
		\sum_{(u, \seq{x})\in Z} r(\seq{x}) \beta^2(u, \seq{x})
		\le
		1
	\]
	and \(R\ge e^{-\delta}\).
	Altogether, we have
	\[
		\sum_{x, y} f^2(x+y) \sqrt{q(x)q(y)}
		\ge
		L_fL_\alpha
		\ge
		R^2
		\ge
		e^{-2\delta}
		\ge 
		1-2\delta
	\]
	and the desired estimate follows upon rearranging.	
\end{proof}

\section{Concluding Remarks}\label{sec:conc}
\subsection{Groups of bounded torsion}
Using Proposition~\ref{lem:ell-mystery} instead of Proposition~\ref{lem:mystery},
it is straightforward to generalise the main result to groups of bounded torsion. 
Unfortunately, with the present method the general case seems to require more 
than~\(12\) summands. Without working out the details and trusting that further 
progress is nigh, we only record the conclusion one can reach in this manner. 

\begin{thm}\label{thm:51}
	Fix \(\ell\in\NN\). For every subset \(A\) of an \(\ell\)-torsion 
	group \(G\) of density \(\alpha>0\), there exists a subgroup 
	\(H\subseteq (2\ell+2)A-(2\ell+2)A\) such 
	that \(\log(|G|/|H|)\le O_\ell(\log^2(2\alpha^{-1}))\). \qed
\end{thm}

\subsection{Density version}\label{subsec:density}
In some applications of Bogolyubov's lemma, one needs the elements of the large 
Bohr set or subspace to admit more than just one representation as an element 
of \(nA-nA\). Instead, one needs that the number of such representations has a 
reasonable order of magnitude. Concretely, if \(A\subseteq G\) has 
density \(\alpha\), then for an average~\({x\in G}\) there 
are \(\alpha^{12}|G|^{11}\) solutions of \(x=(a_1+\dots+a_6)-(a_7+\dots+a_{12})\)
with \((a_1, \dots, a_{12})\in A^{12}\). 
The next subsection requires a large subspace contained in \(6A-6A\) all of whose 
elements possess at least~\(\Omega(\alpha^{O(1)}|G|^{11})\) such representations. 
This is rendered by the following variant of Theorem~\ref{thm:main}.

\begin{thm}\label{thm:52}
	Given a binary vector space \(G\) of size \(N\) and a set~\(A\subseteq G\) 
	of density~\({\alpha>0}\), there exists a subspace \(U\le G\) of codimension 
	at most \(360\log^2(\alpha^{-1})\) such that for every vector \(u\in U\) 
	the number of \(12\)-tuples \((a_1, \dots, a_{12})\in A^{12}\) 
	satisfying 
	\[
		u=(a_1+\dots+a_6)-(a_7+\dots+a_{12})
	\] 
	is at least \(\frac 19\alpha^{18}N^{11}\). 
\end{thm}  

\begin{proof}
	The main argument in \ssign\ref{sec:proof} yields two probability 
	measures \(p\) and \(t\) on~\(G\) such that \(N\|p\|_\infty\le\exp(45L^2)\), 
	the support of \(t\) is \(3A-3A\), 
	and \(\big\|p\star \sqrt{t}\big\|^2_2\ge \frac 34\).
	We need an upper bound on \(t\star t\), 
	which hinges on the explicit definition of \(t\) given earlier. 
	Setting \(r_k=(\Ind_A\star\Ind_{-A})^{\star k}\) for every natural number \(k\), 
	we find
	\[
		s
		=
		\frac{r_1^2}{E(A)}
		\le 
		\frac{|A| r_1}{E(A)}
		\overset{\eqref{eq:2203}}
		\le 
		\frac{r_1}{\alpha^3N^2}\,,
	\]
	whence
	\begin{equation}\label{eq:0155}
		t\star t=s^{\star 6}\le \alpha^{-18}N^{-12}r_6\,.
	\end{equation}
	
	Next we repeat the proof of Lemma~\ref{lem:31} with the larger 
	spectrum \(S_\bullet=\Spec_{1/2}(p)\). Lemma~\ref{lem:chang}
	implies \(\dim\langle S_\bullet\rangle\le 8\log(N\|p\|_\infty)\le 360L^2\).
	So it suffices to check that \(U=S_\bullet^\perp\) has the desired property. 
	For every \(u\in U\), the proof of Lemma~\ref{lem:31} 
	discloses \(\big\|T_u \sqrt{t}-\sqrt{t}\big\|_2^2<\frac 43\)
	and, therefore, \((\sqrt{t}\star\sqrt{t})(u)>\frac 13\). 
	Owing to the Cauchy-Schwarz inequality, this yields
	\[
		\tfrac 19
		<
		(\sqrt{t}\star\sqrt{t})(u)^2
		\le
		N\, (t\star t)(u)
		\overset{\eqref{eq:0155}}{\le}
		 \alpha^{-18}N^{-11}r_6(u)
	\]
	or, equivalently, \(r_6(u)>\frac19\alpha^{18}N^{11}\).
\end{proof}

It should be clear that an analogous result can be formulated and proved 
for groups of bounded torsion. 

\subsection{Bilinear Bogolyubov} Gowers and Mili\'cevi\'c~\cite{GM20} and, 
independently, Bienvenu and L\^{e}~\cite{BL19} established bilinear versions 
of Bogolyubov's lemma applicable to vector spaces over an arbitrary finite 
field \(\FF\). 
To describe their result, we fix two vector spaces~\(V\) and~\(W\) over~\(\FF\). 
For subspaces \(V'\le V\), \(W'\le W\), and bilinear forms \(\beta_1, \dots, \beta_r\colon V\times W\lra \FF\), we call the set 
\[
	\bigl\{(v, w)\in V'\times W'\colon \beta_1(v, w)=\dots=\beta_r(v, w)=0\bigr\}
\]
a {\it bilinear variety} and refer to the number \(\codim(V')+\codim(W')+r\) 
as its {\it rank}. Given a dense set \(A\subseteq V\times W\) one wants to 
find inside a set derived from \(A\) in a suitable manner a bilinear variety 
whose rank is bounded by a function of the density of \(A\). Notably, we define 
\begin{align*}
	\Phi_1(A)&=\bigl\{(v_1-v_2, w)\colon (v_1, w), (v_2, w)\in A\bigr\}\,, \\
	\Phi_2(A)&=\bigl\{(v, w_1-w_2)\colon (v, w_1), (v, w_2)\in A\bigr\}
\end{align*}
for every \(A\subseteq V\times W\); moreover, for every word \(\seq{m}=m_1\cdots m_k\)
over the alphabet \(\{1, 2\}\), 
we stipulate \(\Phi_{\seq{m}}=\Phi_{m_1}\circ\dots\circ\Phi_{m_k}\).

Gowers and Mili\'cevi\'c~\cite{GM20} proved that if \(A\subseteq V\times W\) has 
density \(\alpha>0\), then \(\Phi_{22112}(A)\) contains a bilinear variety 
whose rank is at most \(\exp(\exp(\log^{O(1)}(\alpha^{-1})))\) and the result 
of Bienvenu and L\^{e}~\cite{BL19} was similar, albeit with a longer word 
and a worse bound. 
Subsequently, Hosseini and Lovett~\cite{HoLo19} improved this to 
\(\Phi_{122122211}(A)\)\footnote[1]{Again the precise word is far less relevant 
than the bound on the rank as a function of~\(\alpha\).} containing a bilinear 
variety of rank \(O(\log^{64+o(1)}(\alpha^{-1}))\). In all these results, the 
implied constants depend on the base field~\(\FF\). 

For binary spaces, one can incorporate Theorem~\ref{thm:52} and the recent 
polynomial Freiman theorem due to Gowers, Green, Manners, and Tao~\cite{GGMT25} 
into the argument of Hosseini and Lovett, thereby reducing the exponent 
from~\(64+o(1)\) to~\(8\).  

\begin{thm}\label{thm:53}
	Given two binary vector spaces \(V\), \(W\), and a subset \(A\subseteq V\times W\)
	of density \(\alpha>0\), there exists a bilinear variety 
	in \(\Phi_{122221222221111}(A)\)
	whose rank is at most~\(O(\log^8(\alpha^{-1}))\).  \qed
\end{thm}

\begin{proof}
	Assuming that the reader is armed with a copy of~\cite{HoLo19}, we only indicate 
	the required changes. Following the first two steps in Section~2 of that article 
	and exploiting the inclusion \(8X-8X\subseteq 6X-6X\), we obtain  
	some \(d=O(\log^2(\alpha^{-1}))\) and a set \(B^2\subseteq \Phi_{22221111}(A)\) 
	of the form \(B^2=\bigdcup_{y\in W'} V_y\times \{y\}\), where \(W'\le W\) 
	is a subspace of codimension \(d\) and for every \(y\in W'\) the 
	subspace \(V_y\le V\) has codimension \(d\).  
	
	The next two steps lead to a set \(B^4\subseteq \Phi_{12}(B^2)\), which has the 
	form 
	\[
		B^4
		=
		\bigl\{(v, w)\in V\times T\colon \beta_1(v, w)=\dots=\beta_r(v, w)=0\bigr\}\,
	\]
	where \(T\subseteq W'\) has density \(|T|/|W'|\ge \exp(-\log^4(\alpha^{-1}))\)
	and \(\beta_1, \dots, \beta_r\) are bilinear forms whose number 
	is \(r=O(\log^2(\alpha^{-1}))\). Here, we use a modified 
	form of \cite{HoLo19}*{Theorem~2.2} in which the 
	term \(\exp(-O(\log^4(\alpha^{-1})))\) appearing in the last formula 
	is replaced by \(\Omega(\alpha^{-O(1)})\). As explained in~\cite{Green05PFR}, 
	this strengthening follows from the polynomial Freiman 
	theorem established in~\cite{GGMT25}.
	
	Finally, the last two steps in~\cite{HoLo19} show how to find a bilinear
	variety \(B^6\subseteq \Phi_{12222}(B^4)\) of rank at 
	most \(O(\log^8(\alpha^{-1}))\), the only change being that 
	Theorem~\ref{thm:52} is used at the obvious moment. 
\end{proof}

For vector spaces over a field~\(\FF\) of characteristic~\(p\), one can produce 
the bound \(O_{|\FF|}(\log^8(\alpha^{-1}))\) and the word \(12^{m+2}12^{m+3}1^{m+2}\),
where \(m=\lceil\log_2(p+1)\rceil\). This requires an appeal to a more general 
version of the polynomial Freiman theorem also obtained by Gowers, Green, Manners, 
and Tao~\cite{GGMT26} 

\section*{Acknowledgement} 
We are very grateful to \foreignlanguage{russian}{Алексей Михайлович Зотов} 
(Alexei Zotov), the father of Sofia Zotova, for visiting 
the \foreignlanguage{russian}{Библиотека физического факультета МГУ}
(Library of the physics faculty of Moscow State University) and sending 
us photographs of a Russian version of~\cite{Bo39}.

%
%
%
%

\end{document}